\documentclass{amsart}

\usepackage[english]{babel}

\usepackage[letterpaper,top=2cm,bottom=2cm,left=3cm,right=3cm,marginparwidth=1.75cm]{geometry}

\usepackage{enumitem}
\setlist[enumerate]{label=\textup{(\roman*)},ref=\roman*}
\usepackage{amssymb}
\usepackage{amsmath}
\usepackage{amsthm}
\usepackage{graphicx}
\usepackage{physics}
\usepackage{tikz-cd}
\usetikzlibrary{arrows.meta,calc}
\usepackage{mathtools}
\usepackage[all]{xy}
\usepackage{xcolor}
\usepackage{booktabs}
\usepackage{tabularx}
\usepackage{float}
\usepackage{stmaryrd}
\usepackage{appendix}

\usepackage{csquotes}
\usepackage[backend=biber,style=alphabetic,sorting=nyt,giveninits=true,maxbibnames=99,isbn=false]{biblatex}
\DeclareDelimFormat{multicitedelim}{\addcomma\space}
\usepackage[colorlinks=true, allcolors=blue]{hyperref}
\usepackage[nameinlink]{cleveref}

\theoremstyle{plain}
\newtheorem{theorem}{Theorem}[section]
\newtheorem{corollary}[theorem]{Corollary}
\newtheorem{lemma}[theorem]{Lemma}
\newtheorem{proposition}[theorem]{Proposition}
\newtheorem{conjecture}[theorem]{Conjecture}
\theoremstyle{definition}
\newtheorem{definition}[theorem]{Definition}
\newtheorem{remark}[theorem]{Remark}

\crefname{theorem}{Theorem}{Theorems}
\crefname{lemma}{Lemma}{Lemmas}
\crefname{proposition}{Proposition}{Propositions}
\crefname{corollary}{Corollary}{Corollaries}
\crefname{conjecture}{Conjecture}{Conjectures}
\crefname{assumption}{Assumption}{Assumptions}

\newcommand{\Db}{\mathrm{D}^{\mathrm{b}}}

\newcommand{\cO}{\mathcal{O}}

\newcommand{\PP}{\mathbb{P}}
\newcommand{\CC}{\mathbb{C}}
\DeclareMathOperator{\Hom}{Hom}
\DeclareMathOperator{\Aut}{Aut}
\newcommand{\Pic}{\operatorname{Pic}}
\newcommand{\Supp}{\operatorname{Supp}}
\newcommand{\Tot}{\operatorname{Tot}}
\newcommand{\Bl}{\operatorname{Bl}}
\newcommand{\Ext}{\operatorname{Ext}}
\newcommand{\rk}{\operatorname{rk}}
\newcommand{\pr}{\operatorname{pr}}
\newcommand{\id}{\operatorname{id}}
\newcommand{\cI}{\mathcal{I}}
\title[Counterexamples to the inequality part of the DK conjecture]{Counterexamples to the inequality part of the DK conjecture in every dimension at least three}

\author[N. Zhang]{Nantao Zhang}
\address{N. Zhang: School of Mathematics, Sun Yat-sen University, Guangzhou 510275, China}
\email{zhangnt@mail.sysu.edu.cn}

\author[S. Zhang]{Shizhuo Zhang}
\address{S. Zhang: School of Mathematics, Sun Yat-sen University, Guangzhou 510275, China}
\email{zhangshzh28@mail.sysu.edu.cn}

\date{\today}
\begin{document}
\begin{abstract}
For every \(n \geq 3\), we construct smooth projective complex \(n\)-folds \(X_{n}\) and \(Y_{n}\) with \(X_{n} <_{K} Y_{n}\) such that \(\Db(X_{n})\) admits no fully faithful exact functor to \(\Db(Y_{n})\). In dimension at least four, the obstruction is the absence of exceptional objects on \(Y_{n}\). The threefold examples are \(\PP^{1}\)-bundles related by an elementary transformation, and the obstruction is a congruence modulo \(3\) satisfied by the Euler pairing. These examples disprove the inequality part of the DK conjecture.
\end{abstract}
\maketitle

\section{Introduction}
\label{sec:intro}

\subsection{The DK conjecture}

We write \(\Db(X)\) for the bounded derived category of coherent sheaves on a variety \(X\). It determines \(X\) when the canonical or anticanonical bundle is ample \cite{BO01}, but nonisomorphic varieties can have equivalent derived categories. Such varieties are called \emph{\(D\)-equivalent}. An abelian variety and its dual provide a basic example \cite{Muk81}. Since the work of Bondal and Orlov \cite{BO95}, a central question has been how \(\Db(X)\) changes under birational modifications of \(X\).

The canonical divisor enters the derived category through the Serre functor \(G \mapsto G \otimes \omega_{X}[\dim X]\), and it also controls the minimal model program (MMP). The basic birational operations suggest a common pattern: blowing up a smooth center adds semiorthogonal components to the derived category\cite{Orl93}, standard flips induce fully faithful functors, and standard flops induce equivalences \cite{BO95}. Bondal and Orlov proposed viewing the MMP as a minimization of the derived category within a birational class \cite{BO95,BO02}. See \cite{Kaw17,Kuz14} for surveys. The precise form of the conjecture compares canonical divisors on a common resolution.

\begin{definition}[{\cite[Definition~1.1]{Kaw17}, see also \cite{Wan98,BO02}}]
\label{def:k-comparison}
Let \(\varphi : X \dashrightarrow Y\) be a birational map between smooth projective complex varieties, and fix a smooth projective common resolution
\[
  X \xleftarrow{p} W \xrightarrow{q} Y,
  \qquad \varphi = q \circ p^{-1}.
\]
\begin{enumerate}
\item The map \(\varphi\) is a \emph{\(K\)-equivalence}, written \(X \sim_{K} Y\), if \(p^{*} K_{X} \sim q^{*} K_{Y}\).
\item The map is a \emph{\(K\)-inequality}, written \(X \leq_{K} Y\), if \(p^{*} K_{X} + E \sim q^{*} K_{Y}\) for some effective divisor \(E\) on \(W\).
\end{enumerate}
Here \(\sim\) denotes linear equivalence. These relations depend on the chosen birational map, and are unchanged when one passes to a higher common resolution. We write \(X <_{K} Y\) if \(X \leq_{K} Y\) but \(X \not \sim_{K} Y\).
\end{definition}

For smooth quasi-projective varieties, we use the same definitions with a smooth common resolution whose maps to both varieties are proper.

\begin{conjecture}[DK conjecture of Bondal--Orlov {\cite[Conjecture~4.4]{BO02}} and Kawamata {\cite{Kaw02}, \cite[Conjecture~1.2]{Kaw17}}]
\label{conj:dk}
Let \(X\) and \(Y\) be smooth projective complex varieties.
\begin{enumerate}
\item If \(X \sim_{K} Y\), then there is an exact equivalence \(\Db(X) \simeq \Db(Y)\).
\item If \(X \leq_{K} Y\), then there is a fully faithful exact functor \(\Db(X) \to \Db(Y)\).
\end{enumerate}
\end{conjecture}

In the terminology of Bondal and Orlov, the two parts concern \emph{generalized flops} and \emph{generalized flips}, respectively. Derived equivalences are known for threefold flops \cite{Bri02}, for Mukai flops \cite{Kaw02,Nam03}, for the stratified Mukai flop treated in \cite{Kaw06Mukai}, and for suitable wall-crossings in geometric invariant theory \cite{HL15,BFK19}. The inequality part of the DK conjecture holds for blow-ups along smooth centers \cite{Orl93}, for standard flips \cite{BO95,BFR22}, and for toric birational maps \cite{Kaw06}. Further results cover the toroidal setting \cite{Kaw05,Kaw17} and flips of Grassmannian type \cite{LX25,Ram25}.

\subsection{Main results}

We show that the inequality part of \Cref{conj:dk} fails in every dimension at least three. We give two constructions, with different categorical obstructions. The first produces examples in every dimension at least four.

\begin{theorem}[See \Cref{thm:global}]
\label{thm:main}
For every \(n \geq 4\), there exist smooth projective complex \(n\)-folds \(X\) and \(Y\) with the following properties.
\begin{enumerate}
\item \(X <_{K} Y\).
\item The category \(\Db(Y)\) has no exceptional object, whereas \(\Db(X)\) contains one.
\end{enumerate}
So there is no fully faithful exact functor \(\Db(X) \to \Db(Y)\), and \Cref{conj:dk}\textup{(ii)} fails for the pair \((X, Y)\).
\end{theorem}

An object \(Q\) is \emph{exceptional} if \(\Hom(Q, Q) = \CC\) and \(\Hom(Q, Q[k]) = 0\) for \(k \neq 0\). Fully faithful exact functors preserve exceptional objects, which proves the last assertion. The examples of \Cref{thm:main} are \(X_{4} \times \PP^{n - 4}\) and \(Y_{4} \times \PP^{n - 4}\) for a fixed pair of fourfolds. More generally, by \Cref{prop:criterion}, the absence of exceptional objects on \(Y_{4}\) persists after taking the product with any smooth projective variety.

The second construction treats the remaining case of dimension three.

\begin{theorem}[See \Cref{thm:three-general}]
\label{thm:three}
There exist smooth projective complex threefolds \(X\) and \(Y\) with the following properties.
\begin{enumerate}
\item \(X <_{K} Y\).
\item There is no fully faithful exact functor \(\Db(X) \to \Db(Y)\).
\end{enumerate}
In particular, \Cref{conj:dk}\textup{(ii)} fails for the pair \((X, Y)\).
\end{theorem}

Together, these results determine the sharp dimension threshold.

\begin{corollary}
\label{cor:sharp}
The inequality part of \Cref{conj:dk} holds for smooth projective varieties of dimension at most two and fails in every dimension \(n \geq 3\).
\end{corollary}
\begin{proof}
Birational smooth projective curves are isomorphic. For surfaces, suppose that \(X \leq_{K} Y\), and choose a smooth common resolution \(X \xleftarrow{p} W \xrightarrow{q} Y\). Put \(A = K_{W} - p^{*} K_{X}\) and \(B = K_{W} - q^{*} K_{Y}\). These relative canonical divisors are effective, with supports equal to the exceptional loci of \(p\) and \(q\), respectively. The inequality gives \(A \sim B + E\) for an effective divisor \(E\). Since \(A\) is \(p\)-exceptional, \(p_{*} \cO_{W}(A) = \cO_{X}\), so \(h^{0}(W, \cO_{W}(A)) = 1\). Thus \(A\) is the unique effective divisor in its linear equivalence class, and \(A = B + E\).

Every curve contracted by \(q\) is therefore contracted by \(p\), and the rigidity lemma gives a birational morphism \(\psi : Y \to X\) with \(p = \psi \circ q\). Such a morphism is a composition of blow-ups at smooth points, so its derived pullback is fully faithful by \cite{Orl93}. The negative statement follows from \Cref{thm:main,thm:three}.
\end{proof}

The higher-dimensional construction also has a quasi-projective version, stated in \Cref{thm:local}, in which the varieties are projective over the affine rank-one determinantal cone. It disproves the special case of \cite[Conjecture~1.1]{Kaw06Mukai} with zero boundary divisors and identity smooth covers.

\subsection{Organization and conventions}

In \Cref{sec:local} we construct the local model, carry out the K-theoretic Euler computations, and prove \Cref{thm:local}. In \Cref{sec:global} we globalize the construction over an abelian sixfold and prove \Cref{thm:main}, using the projective support statement of \Cref{lem:fiber-support}. In \Cref{sec:count-dimens-3} we prove \Cref{thm:three} by means of an elementary transformation and a congruence for the Euler pairing.

We work over \(\CC\), and all functors between derived categories are \(\CC\)-linear. The support of an object is the union of the supports of its cohomology sheaves. Projective bundles parametrize lines and carry the tautological subbundle \(\cO(-1)\). With this convention, the exceptional divisor of the blow-up of \(X\) along a smooth center \(T\) is \(\PP_{T}(N_{T / X})\).

\subsection*{Acknowledgements}
The authors would like to thank Dongjian Wu for several helpful discussions.

\subsection*{AI disclosure}
While studying a different problem, the authors found the first counterexample with the help of ChatGPT~6.1. Bot the simplified arguments and counterexamples presented here were discovered by ChatGPT. The authors have checked all arguments and take sole responsibility for their correctness.

\section{The local model}
\label{sec:local}

Let
\[
  V_{0} = \{ M \in \operatorname{Mat}_{2 \times 3}(\CC) : \rk M \leq 1 \}
\]
be the affine determinantal cone, with vertex \(0\). Its two incidence resolutions are
\begin{equation}
  \label{eq:locals}
  Z_{0} = \Tot_{\PP^{1}} \bigl(\cO_{\PP^{1}}(-1)^{\oplus 3}\bigr), \qquad
  X_{0} = \Tot_{\PP^{2}} \bigl(\cO_{\PP^{2}}(-1)^{\oplus 2}\bigr).
\end{equation}
They record, respectively, a line containing the image of the matrix and a line containing its rows. The maps to \(V_{0}\) are projective and are isomorphisms away from the vertex. At the vertex, the choices of lines give the fibers \(C_{0} \simeq \PP^{1} \subset Z_{0}\) and \(P_{0} \simeq \PP^{2} \subset X_{0}\), which are the zero sections. In terms of homogeneous coordinates \([s : t]\) on \(\PP^{1}\) and fiber coordinates \(u_{1}, u_{2}, u_{3}\) on \(Z_{0}\), the matrix is
\[
  \begin{pmatrix}
    su_{1} & su_{2} & su_{3} \\
    tu_{1} & tu_{2} & tu_{3}
  \end{pmatrix}.
\]
Define
\begin{equation}
  \label{eq:local-centre}
  S_{0} = \{ u_{3} = 0, \ su_{1} + tu_{2} = 0 \} \subset Z_{0}, \qquad
  Y_{0} = \Bl_{S_{0}} Z_{0}.
\end{equation}
We write \(\pi_{0} : Y_{0} \to Z_{0}\) for the blow-up and \(D_{0}\) for its exceptional divisor.

\begin{theorem}
  \label{thm:local}
The varieties \(X_{0}\) and \(Y_{0}\) are smooth, connected quasi-projective fourfolds, projective over \(V_{0}\). For every \(m \geq 0\), the following hold.
  \begin{enumerate}
    \item \(X_{0} \times \PP^{m} <_{K} Y_{0} \times \PP^{m}\).
    \item The category \(\Db(Y_{0} \times \PP^{m})\) has no exceptional object, whereas \(\Db(X_{0} \times \PP^{m})\) contains one. In particular, there is no fully faithful exact functor from \(\Db(X_{0} \times \PP^{m})\) to \(\Db(Y_{0} \times \PP^{m})\).
  \end{enumerate}
\end{theorem}
The rest of this section is devoted to the proof of \Cref{thm:local}.

\subsection{The common resolution and the \texorpdfstring{\(K\)}{K}-difference}
\label{sec:common-resolution-k}

The homomorphism of vector bundles
\[
  \cO_{\PP^{1}}(-1)^{\oplus 3} \to \cO_{\PP^{1}} \oplus \cO_{\PP^{1}}(-1), \qquad
  (u_{1}, u_{2}, u_{3}) \mapsto (su_{1} + tu_{2}, u_{3})
\]
is surjective, with kernel \(\cO_{\PP^{1}}(-2)\). Hence \(S_{0} \simeq \Tot_{\PP^{1}} \cO_{\PP^{1}}(-2)\) is smooth and irreducible. It contains \(C_{0}\) and satisfies
\begin{equation}
  \label{eq:local-normalsC}
  N_{C_{0} / S_{0}} \simeq \cO_{\PP^{1}}(-2), \qquad
  N_{S_{0} / Z_{0}}|_{C_{0}} \simeq \cO_{\PP^{1}} \oplus \cO_{\PP^{1}}(-1).
\end{equation}
Thus \(Y_{0}\) is smooth and connected. Its map to \(V_{0}\) is projective, being the composite of a blow-up and the incidence resolution.

The roof of the standard flip is
\[
  U_{0} = \Tot_{\PP^{1} \times \PP^{2}} \cO_{\PP^{1} \times \PP^{2}}(-1, -1).
\]
The maps \(b_{Z, 0} : U_{0} \to Z_{0}\) and \(b_{X, 0} : U_{0} \to X_{0}\) are the blow-ups of \(C_{0}\) and \(P_{0}\), respectively, with common exceptional divisor \(E_{0} \simeq \PP^{1} \times \PP^{2}\) \cite{BO95,BFR22}. The discrepancy formulas are
\begin{equation}
  \label{eq:local-discrep}
  K_{U_{0}} = b_{Z, 0}^{*} K_{Z_{0}} + 2 E_{0}
  = b_{X, 0}^{*} K_{X_{0}} + E_{0}.
\end{equation}
Let \(S'_{0} \subset U_{0}\) be the strict transform of \(S_{0}\). Since \(C_{0}\) is a Cartier divisor on \(S_{0}\), the map \(S'_{0} \to S_{0}\) is an isomorphism. The flag of smooth subvarieties \(C_{0} \subset S_{0} \subset Z_{0}\) gives
\begin{equation}
  \label{eq:local-ideal}
  \cI_{S_{0}} \cO_{U_{0}} = \cO_{U_{0}}(-E_{0}) \cI_{S'_{0}}.
\end{equation}
Indeed, choose local coordinates with \(\cI_{C_{0}} = (v_{1}, v_{2}, v_{3})\) and \(\cI_{S_{0}} = (v_{2}, v_{3})\). On the \(v_{1}\)-chart of the blow-up, the second ideal becomes \(v_{1}(v_{2} / v_{1}, v_{3} / v_{1})\). On the other two charts, its residual ideal is the unit ideal. This proves \eqref{eq:local-ideal} with multiplicity one.

Let \(\mu_{0} : W_{0} \to U_{0}\) be the blow-up of \(S'_{0}\), with prime exceptional divisor \(F_{0}\). The pullback of \(\cI_{S_{0}}\) is now invertible, so the universal property of the blow-up gives a morphism \(q_{0} : W_{0} \to Y_{0}\). Put \(p_{0} = b_{X, 0} \mu_{0}\) and \(r_{0} = b_{Z, 0} \mu_{0}\). We obtain the following commutative diagram:
\[
  \begin{tikzcd}
    & {W_{0} = {\rm Bl}_{S'_{0}} U_{0}} & \\
    {Y_{0} = {\rm Bl}_{S_{0}} Z_{0}} & {U_{0}} \\
    {Z_{0}} & & {X_{0}}
    \arrow["{q_{0}}"', from=1-2, to=2-1]
    \arrow["{\mu_{0}}"{description}, from=1-2, to=2-2]
    \arrow["{r_{0}}"{description}, from=1-2, to=3-1]
    \arrow["{p_{0}}"{description}, from=1-2, to=3-3]
    \arrow["{\pi_{0}}"', from=2-1, to=3-1]
    \arrow["{b_{Z, 0}}", from=2-2, to=3-1]
    \arrow["{b_{X, 0}}"', from=2-2, to=3-3]
  \end{tikzcd}
\]
All these maps are proper and birational over \(V_{0}\), and
\[
  q_{0}^{*} D_{0} = \mu_{0}^{*} E_{0} + F_{0}.
\]
Combining this identity with \eqref{eq:local-discrep} and \(K_{Y_{0}} = \pi_{0}^{*} K_{Z_{0}} + D_{0}\) yields
\[
  q_{0}^{*} K_{Y_{0}} = r_{0}^{*} K_{Z_{0}} + \mu_{0}^{*} E_{0} + F_{0}, \qquad
  p_{0}^{*} K_{X_{0}} = r_{0}^{*} K_{Z_{0}} + \mu_{0}^{*} E_{0}.
\]
Therefore,
\begin{equation}
  \label{eq:local-prime}
  q_{0}^{*} K_{Y_{0}} - p_{0}^{*} K_{X_{0}} = F_{0} > 0.
\end{equation}
In particular, \(X_{0} <_{K} Y_{0}\). The same holds for \(X_{0} \times \PP^{m}\) and \(Y_{0} \times \PP^{m}\): it suffices to replace every variety in the diagram by its product with \(\PP^{m}\), and all the computations remain valid.

\subsection{Fiber geometry and the K-theoretic Euler class}

\begin{lemma}
  \label{lem:affine-support}
Let \(g : Y \to \operatorname{Spec} R\) be a projective morphism from a smooth quasi-projective complex variety to an affine variety. Then every exceptional object of \(\Db(Y)\) is supported on a single fiber of \(g\).
\end{lemma}

\begin{proof}
Let \(Q\) be an exceptional object. Multiplication by functions pulled back from the base gives a unital \(\CC\)-algebra homomorphism
\[
  R \longrightarrow \operatorname{End}(Q) = \CC.
\]
It is evaluation at a closed point \(a\). The maximal ideal of \(a\) acts by zero on \(Q\), hence by zero on every cohomology sheaf of \(Q\). The supports of these sheaves therefore lie in \(g^{-1}(a)\), which is projective.
\end{proof}

Let \(g_{0} : Y_{0} \to V_{0}\) be the induced morphism. Away from the vertex, its nonempty reduced fibers are points or exceptional lines of the blow-up. The reduced fiber over the vertex is
\[
  T_{0} = \PP_{C_{0}}(N_{S_{0} / Z_{0}}|_{C_{0}})
  \simeq \PP_{\PP^{1}}(\cO \oplus \cO(-1)) \simeq \mathbb{F}_{1}.
\]
It lies in \(D_{0} = \PP_{S_{0}}(N_{S_{0} / Z_{0}})\). We write \(h_{0}\) for the pullback of \(c_{1}(\cO_{\PP^{1}}(1))\) along the ruling, and \(\xi_{0}\) for the class of the dual tautological line bundle. The flag \(T_{0} \subset D_{0} \subset Y_{0}\) and \eqref{eq:local-normalsC} give
\begin{equation}
  \label{eq:local-normal}
  0 \longrightarrow \cO_{T_{0}}(-2 h_{0}) \longrightarrow N_{T_{0} / Y_{0}}
  \longrightarrow \cO_{T_{0}}(-\xi_{0}) \longrightarrow 0.
\end{equation}
For a smooth reduced fiber \(T \subset Y_{0}\), put
\[
  e_{T} = \lambda_{-1}(N_{T / Y_{0}})
  = \sum_{j \geq 0}(-1)^{j}[\textstyle \bigwedge^{j} N_{T / Y_{0}}] \in K_{0}(T).
\]

\begin{lemma}
  \label{lem:normal-euler}
If the fiber \(T\) is a point or a line, then \(e_{T} = 0\). For the vertex fiber,
  \begin{equation}
    \label{eq:key}
    e_{T_{0}} = 2[\cO_{z}] \quad \text{in } K_{0}(T_{0}),
  \end{equation}
where \(\cO_{z}\) is the structure sheaf of a closed point \(z \in T_{0}\).
\end{lemma}
\begin{proof}
For a point fiber \(T = \{ x \}\), the normal bundle is trivial of rank four: \(N_{T / Y_{0}} \simeq \cO_{T}^{\oplus 4}\). The multiplicativity of \(\lambda_{-1}\) therefore gives \(e_{T} = 0\). A line fiber \(T \simeq \PP^{1}\) away from the vertex is a fiber of \(D_{0} \to S_{0}\), and its normal bundle in \(D_{0}\) is trivial of rank two. Applying the multiplicativity of \(\lambda_{-1}\) to the normal bundle sequence, we again get \(e_{T} = 0\).

For \(T = T_{0}\), \eqref{eq:local-normal} gives
\[
  e_{T_{0}} = (1 - [\cO_{T_{0}}(-2 h_{0})])(1 - [\cO_{T_{0}}(-\xi_{0})]).
\]
The ideal sheaf sequence of a point on \(\PP^{1}\), pulled back along the ruling, implies
\[
  1 - [\cO_{T_{0}}(-2 h_{0})] = 2[\cO_{\ell}]
\]
for a fiber \(\ell\) of the ruling. Since \(\cO_{T_{0}}(-\xi_{0})|_{\ell} \simeq \cO_{\PP^{1}}(-1)\), the ideal sheaf sequence of a point on \(\ell\) gives
\[
  [\cO_{\ell}](1 - [\cO_{T_{0}}(-\xi_{0})]) = [\cO_{z}].
\]
All closed points of \(\mathbb{F}_{1}\) have the same class in \(K_{0}\), since a point can be moved along a fiber of the ruling and then along a section using the same sequences. This proves \eqref{eq:key} for every \(z\).
\end{proof}

For a regular immersion \(i : T \hookrightarrow H\) between smooth varieties, with \(T\) projective, the \(K\)-theoretic self-intersection formula reads \(Li^{*} i_{*} w = w \, \lambda_{-1}(N_{T / H}^{\vee})\) \cite[Expos\'e~VII, (2.7)]{SGA6}. By duality, the Euler form is
\begin{equation}
  \label{eq:euler-self}
  \chi_{H}(i_{*} u, i_{*} v)
  = \chi_{T} \bigl(u^{\vee} v \, \lambda_{-1}(N_{T / H})\bigr),
  \qquad u, v \in K_{0}(T).
\end{equation}
These Euler pairings are finite because the supports are proper, even when \(H\) is only quasi-projective.

\begin{lemma}
  \label{lem:euler-divisibility}
Let \(H\) be a smooth quasi-projective variety, and let \(i : T \hookrightarrow H\) be a smooth projective closed subvariety. Suppose that \(\lambda_{-1}(N_{T / H}) \in d K_{0}(T)\) for an integer \(d > 1\). Then, for every smooth projective variety \(M\), the Euler pairing of any two bounded complexes of coherent sheaves on \(H \times M\) supported set-theoretically on \(T \times M\) lies in \(d \mathbb{Z}\).
\end{lemma}
\begin{proof}
Let \(j = i \times \id_{M}\). The cohomology sheaves of the two complexes are annihilated by a sufficiently large power of the ideal sheaf of \(T \times M\). The ideal-adic filtrations therefore express the classes of the complexes as \(j_{*} u\) and \(j_{*} v\) with \(u, v \in K_{0}(T \times M)\). Since the varieties are smooth, the Grothendieck groups of coherent sheaves and vector bundles agree. The product form of \eqref{eq:euler-self} gives
\[
  \chi_{H \times M}(j_{*} u, j_{*} v)
  = \chi_{T \times M} \bigl(u^{\vee} v \, \pr_{T}^{*} \lambda_{-1}(N_{T / H})\bigr)
  \in d \mathbb{Z}.
\]
\end{proof}

\subsection{The non-embedding theorem}

\begin{lemma}\label{lem:plane-exceptional}
If a smooth quasi-projective variety \(H\) contains a plane \(i : P \simeq \PP^{2} \hookrightarrow H\) with \(N_{P / H} \simeq \cO_{\PP^{2}}(-1)^{\oplus 2}\), then \(i_{*} \cO_{P} \boxtimes \cO_{\PP^{m}}\) is exceptional on \(H \times \PP^{m}\) for every \(m \geq 0\).
\end{lemma}
\begin{proof}
By the Koszul resolution, the local-to-global Ext spectral sequence reads
\[
  E_{2}^{p, q} = H^{p} \bigl(P, \textstyle \bigwedge^{q} N_{P / H}\bigr)
  \Longrightarrow \Ext_{H}^{p + q}(i_{*} \cO_{P}, i_{*} \cO_{P}).
\]
For \(q = 1, 2\), these terms vanish because \(\cO_{\PP^{2}}(-1)\) and \(\cO_{\PP^{2}}(-2)\) are acyclic. For \(q = 0\), only \(H^{0}(\cO_{P}) = \CC\) survives. The K\"unneth formula then gives the assertion for the product with \(\PP^{m}\).
\end{proof}

\begin{proof}[Proof of \Cref{thm:local}]
Part (i) was proved in \Cref{sec:common-resolution-k}, so it remains to prove (ii).

Suppose that \(Q\) is an exceptional object on \(Y_{0} \times \PP^{m}\). By \Cref{lem:affine-support}, applied to \(g_{0} \circ \pr_{Y_{0}}\), its support lies in \(T \times \PP^{m}\) for a single reduced fiber \(T\) of \(g_{0}\). Each such fiber is smooth, and \Cref{lem:normal-euler} shows that its normal Euler class lies in \(2 K_{0}(T)\). Hence \Cref{lem:euler-divisibility} gives \(\chi(Q, Q) \in 2 \mathbb{Z}\), which contradicts the exceptionality of \(Q\).

On \(X_{0}\), the zero section \(P_{0}\) has normal bundle \(N_{P_{0} / X_{0}} \simeq \cO_{\PP^{2}}(-1)^{\oplus 2}\). \Cref{lem:plane-exceptional} gives an exceptional object on \(X_{0} \times \PP^{m}\) for every \(m\).
\end{proof}

\Cref{thm:local} gives counterexamples, in every dimension at least four, to the quasi-projective formulation of the inequality part of the DK conjecture in \cite[Conjecture~1.1]{Kaw06Mukai}.

\section{Globalization over an abelian variety}
\label{sec:global}

We now globalize the local construction of \Cref{sec:local} inside smooth projective sixfolds and disprove the inequality part of \Cref{conj:dk}. The ambient abelian variety provides the support argument that replaces \Cref{lem:affine-support}.

\subsection{The determinantal fourfold and the blow-up center}

Let \(A\) be an abelian sixfold, and let \(L\) be a very ample line bundle on \(A\). Choose a sufficiently general \(2 \times 3\) matrix \(f = (f_{ij})\) of global sections of \(L\), and set
\[
  V = \{ a \in A : \rk f(a) \leq 1 \}, \qquad B = \{ a \in A : f(a) = 0 \}.
\]
The zero loci of the six entries intersect transversally. Therefore \(B\) is a nonempty reduced zero dimensional subscheme of degree \(\int_{A} c_{1}(L)^{6}\), whose points we call \emph{vertices}. The rank-one degeneracy locus has the expected codimension two and is locally defined by the standard \(2 \times 2\) minors \cite{Ful92,Wey03}.

Let \(Z \subset A \times \PP^{1}\) be the incidence variety recording a line containing the image of \(f\), and let \(X \subset A \times \PP^{2}\) be the one recording a line containing its rows. In terms of homogeneous coordinates \([s : t]\) of the image line, the defining equations of \(Z\) are
\[
  sf_{2 j} - tf_{1 j} = 0, \qquad j = 1, 2, 3.
\]
Thus \(Z\) is cut out by three general sections of the ample line bundle \(L \boxtimes \cO_{\PP^{1}}(1)\). By Bertini's theorem, \(Z\) is a smooth connected fourfold. Over the rank-one locus, both incidence maps are isomorphisms.

Near any \(b \in B\), choose a trivialization of \(L\). Since the six functions \(f_{ij}\) form a system of local parameters at \(b\), the two incidence varieties are \emph{\'etale-locally} isomorphic to the local models in \eqref{eq:locals}, with exceptional loci
\[
  C_{b} \simeq \PP^{1} \subset Z, \qquad P_{b} \simeq \PP^{2} \subset X.
\]
In particular, \(X\) is smooth, projective, and birational to \(Z\).

Consider the smooth irreducible threefold
\[
  H = (f_{13} = f_{23} = f_{11} + f_{22} = 0) \subset A,
\]
and define \(S = Z \times_{A} H\). The three equations defining \(H\) are general linearly independent combinations of the entries of \(f\). On \(H\), the last column of \(f\) vanishes, while the first two columns form a traceless square matrix.

\begin{lemma}\label{lem:surface}
For a general choice of \(f\), the scheme \(S\) is a smooth irreducible projective surface containing every \(C_{b}\). Along each \(C_{b}\), we have
\begin{equation}
  \label{eq:normalsC}
  N_{C_{b} / S} \simeq \cO_{\PP^{1}}(-2), \qquad
  N_{S / Z}|_{C_{b}} \simeq \cO_{\PP^{1}} \oplus \cO_{\PP^{1}}(-1).
\end{equation}
\end{lemma}
\begin{proof}
On \(H\), write the first two columns as \(\bigl(\begin{smallmatrix} x & y \\ z & -x \end{smallmatrix}\bigr)\). The incidence equations on \(H \times \PP^{1}\) reduce to
\begin{equation}
  \label{eq:S-eqs}
  sx + ty = 0, \qquad sz - tx = 0.
\end{equation}
Both left-hand sides are sections of \(M = L|_{H} \boxtimes \cO_{\PP^{1}}(1)\). For each \([s : t]\), the linear map \((x, y, z) \mapsto (sx + ty, sz - tx)\) has rank two. Since \(L\) is globally generated, \(M^{\oplus 2}\) is then generated by these two sections, so a general zero locus is smooth of codimension two. It is nonempty because it contains the curves \(C_{b}\).

The Koszul complex of \eqref{eq:S-eqs} has terms \(M^{-2}\), \((M^{-1})^{\oplus 2}\), and \(\cO\). Kodaira vanishing on \(H\), Serre duality, and the cohomology of \(\PP^{1}\) show that
\[
  H^{i}(H \times \PP^{1}, M^{-j}) = 0 \qquad (j = 1, 2, \ i < 4).
\]
So \(H^{0}(S, \cO_{S}) = \CC\). Thus \(S\) is connected and, being smooth, irreducible.

In the local incidence coordinates at \(b\), the equations of \(S\) become \(u_{3} = 0\) and \(su_{1} + tu_{2} = 0\). Thus the flag \(C_{b} \subset S \subset Z\) is \'etale-locally isomorphic to the flag \(C_{0} \subset S_{0} \subset Z_{0}\) of \eqref{eq:local-centre}, and the normal bundle computation in \eqref{eq:local-normalsC} proves \eqref{eq:normalsC}.
\end{proof}

Set \(Y = \Bl_{S} Z\), with blow-up morphism \(\pi : Y \to Z\) and exceptional divisor \(D\). Then \(Y\) is a smooth projective fourfold.

\subsection{The global common resolution and the \texorpdfstring{\(K\)}{K}-difference}
\label{sec:glob-comm-resol}

Let \(U\) be the incidence resolution recording both the image line and the row line. \'Etale-locally at each vertex, it is
\[
  \Tot_{\PP^{1} \times \PP^{2}} \cO_{\PP^{1} \times \PP^{2}}(-1, -1).
\]
The maps \(b_{Z} : U \to Z\) and \(b_{X} : U \to X\) are the blow-ups of the disjoint curves \(C_{b}\) and of the disjoint planes \(P_{b}\), respectively. These maps form the roof of the standard flip \cite{BO95,BFR22}. Let \(E = \sum_{b \in B} E_{b}\) denotes their common exceptional divisor, the usual discrepancy formula gives
\begin{equation}
  \label{eq:discrep}
  K_{U} = b_{Z}^{*} K_{Z} + 2 E = b_{X}^{*} K_{X} + E.
\end{equation}

Let \(S' \subset U\) be the strict transform of \(S\). Since each \(C_{b}\) is a Cartier divisor on \(S\), the map \(S' \to S\) is an isomorphism. Let \(\mu : W = \Bl_{S'} U \to U\) be the blow-up of \(S'\), with prime exceptional divisor \(F\). The key identity for the flag is
\begin{equation}
  \label{eq:ideal}
  \cI_{S} \cO_{U} = \cO_{U}(-E) \cI_{S'}.
\end{equation}
At each vertex, this follows from the flag computation \eqref{eq:local-ideal}. Away from the curves \(C_{b}\), the map \(U \to Z\) is an isomorphism. Thus the local identity \Cref{eq:local-ideal} globalize, with multiplicity one along every \(E_{b}\).

The pullback of \(\cI_{S}\) to \(W\) is invertible, so the universal property of the blow-up gives a morphism \(q : W \to Y\). Write \(r = b_{Z} \mu\) and \(p = b_{X} \mu\). Since \(q^{*} D = \mu^{*} E + F\) and \(K_{Y} = \pi^{*} K_{Z} + D\), we obtain from \eqref{eq:discrep}
\[
  q^{*} K_{Y} = r^{*} K_{Z} + \mu^{*} E + F, \qquad
  p^{*} K_{X} = r^{*} K_{Z} + \mu^{*} E.
\]
Hence
\begin{equation}
  \label{eq:prime}
  q^{*} K_{Y} - p^{*} K_{X} = F > 0.
\end{equation}
Thus \(X <_{K} Y\). By the product formula for canonical divisors, the corresponding identity holds after taking the product with \(\PP^{m}\), as stated in \Cref{thm:global}.

\subsection{The non-embedding theorem}
\label{sec:projective}

Away from the vertices, the nonempty reduced fibers of the morphism \(g : Y \to V \subset A\) are points or exceptional lines of \(Y \to Z\). Over each \(b \in B\), its reduced fiber is
\[
  T_{b} = \PP_{C_{b}}(N_{S / Z}|_{C_{b}})
  \simeq \PP_{\PP^{1}}(\cO \oplus \cO(-1)) \simeq \mathbb{F}_{1}.
\]
The \'etale-local comparison identifies its normal bundle sequence with \eqref{eq:local-normal}. For the point and line fibers, the normal Euler class is computed as in \Cref{lem:normal-euler}. For every nonempty reduced fiber \(T\),
\begin{equation}
  \label{eq:global-euler}
  \lambda_{-1}(N_{T / Y}) =
  \begin{cases}
    0, & T \text{ is a point or a line}, \\
    2[\cO_{z}], & T = T_{b} \simeq \mathbb{F}_{1},
  \end{cases}
\end{equation}
where \(z\) is any closed point of \(T_{b}\). On the other hand, the planes over the vertices satisfy \(N_{P_{b} / X} \simeq \cO_{\PP^{2}}(-1)^{\oplus 2}\), so \Cref{lem:plane-exceptional} applies to them.

In the projective construction, functions on the base of the contraction no longer provide the support argument of the affine case. The map to the abelian variety gives the following replacement.

\begin{lemma}\label{lem:fiber-support}
Let \(g : T \to A\) be a morphism from a smooth projective complex variety to an abelian variety. If \(Q \in \Db(T)\) satisfies \(\operatorname{End}(Q) = \CC\) and \(Q \otimes g^{*} P \simeq Q\) for every \(P \in \Pic^{0}(A)\), then the support of \(Q\) lies in a single fiber of \(g\). In particular, this holds for every exceptional object of \(\Db(T)\).
\end{lemma}
\begin{proof}
Suppose that \(g(\Supp Q)\) is not finite. Then the support of some cohomology sheaf \(G\) of \(Q\) contains an integral curve \(C\) on which \(g\) is nonconstant. Write \(\nu : \widetilde{C} \to C\) for the normalization and \(b = g \circ \nu\). By Nakayama's lemma, modulo torsion, \(\nu^{*} G\) is a vector bundle of positive rank \(r\) . Taking determinants of the isomorphisms induced by the twists \(Q \otimes g^{*} P \simeq Q\) gives
\[
  b^{*}(P^{\otimes r}) \simeq \cO_{\widetilde{C}}
  \qquad (P \in \Pic^{0}(A)).
\]
Since multiplication by \(r\) on \(\Pic^{0}(A)\) is surjective, \(b^{*}P\) is trivial for every \(P \in \Pic^{0}(A)\). By Albanese--Picard duality, \(b\) is then constant, which is impossible.

Thus \(Q\) is supported on finitely many fibers. These fibers are disjoint, so the decompositions of the cohomology sheaves and the truncation triangles split \(Q\) as a direct sum over the fibers. The condition \(\operatorname{End}(Q) = \CC\) leaves only one nonzero summand.

In the exceptional case, \(T\) is proper over \(A\) and has a classical generator. By Pirozhkov's theorem \cite[Proposition~3.4]{Pir23}, every admissible subcategory is therefore stable under tensoring with \(g^{*} P\). In particular, \(Q \otimes g^{*} P\) belongs to \(\langle Q \rangle \simeq \Db(\CC\text{-Vect})\). It is exceptional and hence isomorphic to \(Q[k]\) for some \(k\). Tensoring with a line bundle preserves cohomological degrees, so \(k = 0\). Hence \(Q\) satisfies the stated hypotheses.
\end{proof}

\begin{proposition}
  \label{prop:criterion}
Let \(g : Y \to A\) be a morphism from a smooth projective complex variety to an abelian variety. Suppose that every nonempty reduced fiber \(T\) of \(g\) is smooth and satisfies \(\lambda_{-1}(N_{T / Y}) \in d K_{0}(T)\) for a fixed integer \(d > 1\). Then, for every smooth projective variety \(M\), the category \(\Db(Y \times M)\) has no exceptional object.
\end{proposition}
\begin{proof}
Apply \Cref{lem:fiber-support} to \(g \circ \pr_{Y} : Y \times M \to A\). An exceptional object \(Q\) would be supported set-theoretically on \(T \times M\) for a single smooth reduced fiber \(T\) of \(g\). Then \Cref{lem:euler-divisibility} would give \(\chi(Q, Q) \in d \mathbb{Z}\), contradicting \(\chi(Q, Q) = 1\).
\end{proof}

\begin{theorem}
\label{thm:global}
Let \(X\), \(Y\), \(W\), \(p\), \(q\) and \(F\) be as constructed above. For every \(m \geq 0\), put
\[
  X_{4 + m} = X \times \PP^{m}, \qquad
  Y_{4 + m} = Y \times \PP^{m}, \qquad
  W_{m} = W \times \PP^{m}.
\]
The maps \(p_{m} = p \times \id_{\PP^{m}}\) and \(q_{m} = q \times \id_{\PP^{m}}\) give a smooth projective common resolution
\[
  X_{4 + m} \xleftarrow{p_{m}} W_{m} \xrightarrow{q_{m}} Y_{4 + m}.
\]
\begin{enumerate}
\item The difference of the canonical divisors is exactly
\[
  q_{m}^{*} K_{Y_{4 + m}} - p_{m}^{*} K_{X_{4 + m}} = F_{m},
  \qquad F_{m} = F \times \PP^{m},
\]
where \(F_{m}\) is a prime divisor. In particular, \(X_{4 + m} <_{K} Y_{4 + m}\).
\item The category \(\Db(Y_{4 + m})\) has no exceptional object, whereas \(\Db(X_{4 + m})\) contains one.
\end{enumerate}
Therefore there is no fully faithful exact functor \(\Db(X_{4 + m}) \to \Db(Y_{4 + m})\).
\end{theorem}
\begin{proof}
The common resolution was constructed in \Cref{sec:glob-comm-resol}, and \textup{(i)} follows from \eqref{eq:prime} and the product formula for canonical divisors. For \textup{(ii)}, \eqref{eq:global-euler} shows that the morphism \(g : Y \to A\) satisfies the hypothesis of \Cref{prop:criterion} with \(d = 2\). Therefore \(\Db(Y \times \PP^{m})\) has no exceptional object for any \(m \geq 0\). On the other hand, the external product
\[
  (i_{b})_{*} \cO_{P_{b}} \boxtimes \cO_{\PP^{m}} \in \Db(X \times \PP^{m}),
\]
where \(i_{b} : P_{b} \hookrightarrow X\) is the inclusion, is exceptional by \Cref{lem:plane-exceptional}. Taking \(m = n - 4\) proves \Cref{thm:main}.
\end{proof}

\section{The counterexample in dimension three}
\label{sec:count-dimens-3}

In this section we prove \Cref{thm:three}. The threefold construction is independent of the local and global fourfold constructions. It gives \(\PP^{1}\)-bundles related by an elementary transformation.

\subsection{The construction}
\label{sec:three-construction}

Let \(A\) be an abelian variety, and let \(\Sigma \subset A\) be a smooth projective surface whose canonical bundle \(K_{\Sigma}\) is ample. Fix a point \(o \in \Sigma\) and let
\[
  g : \widetilde{\Sigma} = \Bl_{o} \Sigma \longrightarrow \Sigma
\]
be the blow-up of \(\Sigma\) at \(o\), with exceptional curve \(i : E \hookrightarrow \widetilde{\Sigma}\). Thus \(E \simeq \PP^{1}\), \(\cO_{E}(E) \simeq \cO_{E}(-1)\), and \(\Pic(\widetilde{\Sigma}) = g^{*} \Pic(\Sigma) \oplus \mathbb{Z} \, E\). Fix an integer \(m \geq 1\) and two sections \(\sigma_{1}, \sigma_{2}\) of \(\cO_{E}(m)\) without a common zero. They define a surjective homomorphism \(\cO_{\widetilde{\Sigma}}^{\oplus 2} \to i_{*} \cO_{E}(m)\) by \((x, y) \mapsto (x|_{E}) \sigma_{1} + (y|_{E}) \sigma_{2}\). Let \(\mathcal{V}\) be its kernel.
\begin{equation}
  \label{eq:three-V}
  0 \longrightarrow \mathcal{V} \longrightarrow \cO_{\widetilde{\Sigma}}^{\oplus 2} \longrightarrow i_{*} \cO_{E}(m) \longrightarrow 0.
\end{equation}
We define
\begin{equation}
  \label{eq:three-XY}
  \begin{gathered}
    X = \Sigma \times \PP^{1}, \qquad
    Y = \PP_{\widetilde{\Sigma}}(\mathcal{V}) \xrightarrow{\pi} \widetilde{\Sigma}, \\
    h = g \circ \pi : Y \to \Sigma,
    \qquad f : Y \xrightarrow{h} \Sigma \hookrightarrow A.
  \end{gathered}
\end{equation}
We write \(Y_{o} = h^{-1}(o) = \pi^{-1}(E)\) for the fiber of \(h\) over the point \(o\).

\begin{lemma}
\label{lem:three-V}
The sheaf \(\mathcal{V}\) and the variety \(Y\) have the following properties.
\begin{enumerate}
\item \(\mathcal{V}\) is locally free of rank two. Near each point of \(E\), one can choose a local equation \(t\) for \(E\) and a basis \(e_{1}, e_{2}\) of \(\cO_{\widetilde{\Sigma}}^{\oplus 2}\) such that \(\mathcal{V}\) is generated by \(e_{1}\) and \(te_{2}\).
\item \(c_{1}(\mathcal{V}) = -E\), and \(c_{2}(\mathcal{V})\) has degree \(m\).
\item The homomorphism \(\mathcal{V}|_{E} \to \cO_{E}^{\oplus 2}\) induced by \eqref{eq:three-V} has kernel isomorphic to \(\cO_{E}(m + 1)\) and image isomorphic to \(\cO_{E}(-m)\). Thus there is an exact sequence
\[
  0 \longrightarrow \cO_{E}(m + 1) \longrightarrow \mathcal{V}|_{E} \longrightarrow \cO_{E}(-m) \longrightarrow 0.
\]
\item \(Y\) is a smooth projective threefold. For \(c \neq o\), the fiber \(h^{-1}(c)\) is a projective line with trivial normal bundle in \(Y\), and \(Y_{o} = \PP_{E}(\mathcal{V}|_{E})\) is a Hirzebruch surface.
\end{enumerate}
\end{lemma}

\begin{proof}
\textup{(i)} Near a given point of \(E\), one of the two sections, say \(\sigma_{2}\), does not vanish. Extend the function \(-\sigma_{1} / \sigma_{2}\) on \(E\) to a function \(\lambda\) on a neighborhood of the point in \(\widetilde{\Sigma}\), and put \(e_{1} = (1, \lambda)\) and \(e_{2} = (0, 1)\). Then \(e_{1}\) maps to zero and \(e_{2}\) maps to a generator of \(\cO_{E}(m)\), so the kernel \(\mathcal{V}\) is generated by \(e_{1}\) and \(te_{2}\).

\textup{(ii)} Since \(\cO_{\widetilde{\Sigma}}(-m E)|_{E} \simeq \cO_{E}(m)\), there is an exact sequence \(0 \to \cO_{\widetilde{\Sigma}}(-(m + 1)E) \to \cO_{\widetilde{\Sigma}}(-m E) \to i_{*} \cO_{E}(m) \to 0\). Together with \eqref{eq:three-V}, this gives \(\operatorname{ch}(\mathcal{V}) = 2 - e^{-m E} + e^{-(m + 1)E}\). Hence \(c_{1}(\mathcal{V}) = -E\) and \(\operatorname{ch}_{2}(\mathcal{V}) = \tfrac{2 m + 1}{2} E^{2}\), so that \(c_{2}(\mathcal{V}) = \tfrac{1}{2} c_{1}(\mathcal{V})^{2} - \operatorname{ch}_{2}(\mathcal{V}) = -m E^{2}\), which has degree \(m\).

\textup{(iii)} In the local description of \textup{(i)}, the homomorphism \(\mathcal{V}|_{E} \to \cO_{E}^{\oplus 2}\) sends \(e_{1}\) to \(e_{1}\) and \(te_{2}\) to zero. Its image is therefore the kernel of \(\cO_{E}^{\oplus 2} \to \cO_{E}(m)\), a line bundle of degree \(-m\). The kernel of the induced map is a line subbundle of \(\mathcal{V}|_{E}\) of degree \(\deg(\mathcal{V}|_{E}) + m = -E^{2} + m = m + 1\).

\textup{(iv)} This follows because \(h\) is a \(\PP^{1}\)-bundle over \(\Sigma \setminus \{ o \}\).
\end{proof}

\subsection{The common resolution and the \texorpdfstring{\(K\)}{K}-difference}
\label{sec:three-k}

Let \(U = \widetilde{\Sigma} \times \PP^{1} = \PP_{\widetilde{\Sigma}}(\cO_{\widetilde{\Sigma}}^{\oplus 2})\). The morphism
\[
  \beta = g \times \id : U \longrightarrow X
\]
is the blow-up of \(X\) along the curve \(\{ o \} \times \PP^{1}\), with exceptional divisor \(P_{0} = E \times \PP^{1}\). The kernel of \(\cO_{E}^{\oplus 2} \to \cO_{E}(m)\) is a line subbundle of \(\cO_{E}^{\oplus 2}\) and defines a section \(\Gamma \subset P_{0}\) of the projection \(P_{0} \to E\). This section is the graph of the morphism \([\sigma_{2} : -\sigma_{1}] : E \to \PP^{1}\), which has degree \(m\). In the same way, the line subbundle \(\cO_{E}(m + 1) \subset \mathcal{V}|_{E}\) in \Cref{lem:three-V}\textup{(iii)} defines a section \(C \subset Y_{o}\) of the projection \(Y_{o} \to E\). The inclusion \(\mathcal{V} \subset \cO_{\widetilde{\Sigma}}^{\oplus 2}\) induces a birational map
\[
  \epsilon : Y = \PP_{\widetilde{\Sigma}}(\mathcal{V}) \dashrightarrow \PP_{\widetilde{\Sigma}}(\cO_{\widetilde{\Sigma}}^{\oplus 2}) = U
\]
over \(\widetilde{\Sigma}\). The map \(\epsilon\) is an isomorphism over \(\widetilde{\Sigma} \setminus E\). It is the inverse of the \emph{elementary transformation} of the \(\PP^{1}\)-bundle \(U \to \widetilde{\Sigma}\) along the curve \(\Gamma\).

Let \(u : W = \Bl_{\Gamma} U \to U\) be the blow-up of \(U\) along \(\Gamma\), with exceptional divisor \(F\), and let \(P \subset W\) be the strict transform of \(P_{0}\).

\begin{proposition}
\label{prop:three-resolution}
The variety \(W\) is the closure of the graph of \(\epsilon\). Its projection \(q : W \to Y\) is the blow-up of \(Y\) along \(C\), with exceptional divisor \(P\), and \(F\) is the strict transform of \(Y_{o}\). With \(p = \beta \circ u : W \to X\), the diagram
\[
  X \xleftarrow{p} W \xrightarrow{q} Y
\]
is a smooth projective common resolution.
\end{proposition}
\begin{proof}
The assertion is local over \(\widetilde{\Sigma}\) and is clear over \(\widetilde{\Sigma} \setminus E\). Near a point of \(E\), we use \(t\), \(e_{1}\), and \(e_{2}\) as in \Cref{lem:three-V}\textup{(i)} and take homogeneous fiber coordinates \([x : y]\) on \(Y\) and \([u_{0} : v_{0}]\) on \(U\). The corresponding lines are spanned by \(x \, e_{1} + y \, te_{2}\) and \(u_{0} e_{1} + v_{0} e_{2}\), respectively. In these coordinates, \(\epsilon\) is given by \([u_{0} : v_{0}] = [x : ty]\), the curve \(C\) is \(\{ x = t = 0 \}\), the curve \(\Gamma\) is \(\{ v_{0} = t = 0 \}\), and the closure of the graph of \(\epsilon\) is
\[
  \{ \, u_{0} \, ty = v_{0} \, x \, \} \subset Y \times_{\widetilde{\Sigma}} U.
\]
Over the chart \(y = 1\) of \(Y\), this is the blow-up of the ideal \((x, t)\) defining \(C\), and over the chart \(x = 1\), it is the graph of a morphism. Symmetrically, over the chart \(u_{0} = 1\) of \(U\), it is the blow-up of the ideal \((v_{0}, t)\) of \(\Gamma\), and over the chart \(v_{0} = 1\), it is the graph of a morphism. Hence the closure of the graph is both \(\Bl_{C} Y\) and \(\Bl_{\Gamma} U = W\). The exceptional divisor of \(q\) lies over \(\{ x = t = 0 \}\) and maps onto \(P_{0} = \{ t = 0 \} \subset U\). The exceptional divisor of \(u\) lies over \(\{ v_{0} = t = 0 \}\) and maps onto \(Y_{o} = \{ t = 0 \} \subset Y\).

The variety \(W\) is smooth and projective because \(\Gamma\) is a smooth curve in \(U\). Both \(q\) and \(p = \beta \circ u\) are proper birational morphisms, so they give the asserted common resolution.
\end{proof}

The varieties and maps of the construction are displayed in the following diagram.
\[
  \begin{tikzcd}[column sep = large, row sep = large]
    & W \arrow[dl, "q"'] \arrow[d, "u"] \arrow[dr, "p"] & \\
    Y \arrow[r, dashed, "\epsilon"] \arrow[d, "\pi"'] & U \arrow[r, "\beta"] \arrow[d] & X \arrow[d, "\pr_{\Sigma}"] \\
    \widetilde{\Sigma} \arrow[r, equal] & \widetilde{\Sigma} \arrow[r, "g"] & \Sigma
  \end{tikzcd}
\]

\begin{proposition}
\label{prop:three-k}
With the notation of \Cref{prop:three-resolution}, the canonical divisors satisfy
\[
  K_{W} = q^{*} K_{Y} + P = p^{*} K_{X} + P + 2 F,
\]
and consequently
\begin{equation}
  \label{eq:three-prime}
  q^{*} K_{Y} - p^{*} K_{X} = 2 F.
\end{equation}
In particular, \(X <_{K} Y\).
\end{proposition}
\begin{proof}
Since the three blow-ups have smooth curves as centers, the blow-up formula gives
\[
  K_{W} = q^{*} K_{Y} + P, \qquad
  K_{W} = u^{*} K_{U} + F, \qquad
  K_{U} = \beta^{*} K_{X} + P_{0}.
\]
Since \(\Gamma\) is a smooth curve on \(P_{0}\), the total transform of \(P_{0}\) is \(u^{*} P_{0} = P + F\). Combining the last two formulas gives \(K_{W} = p^{*} K_{X} + P + 2 F\). Comparison with the first formula proves \eqref{eq:three-prime}, and hence \(X <_{K} Y\).

\end{proof}

\subsection{The obstruction to a fully faithful functor}
\label{sec:ob-ful}

Let \(\pr_{\Sigma}\) and \(\pr_{\PP^{1}}\) denote the projections of \(X\), and write \(\cO_X(i) = \pr_{\PP^{1}}^{*}\cO_{\PP^{1}}(i)\).

\begin{lemma}
\label{lem:three-point-support}
Let \(\Phi : \Db(X) \to \Db(Y)\) be a fully faithful exact functor. For every \(b \in \Sigma\), the object \(Q_b = \Phi(\cO_{\ell_b})\), where \(\ell_b = \{b\} \times \PP^{1}\), is supported on a single fiber of \(h\).
\end{lemma}
\begin{proof}
Since \(R\pr_{\Sigma *}\cO_X = \cO_{\Sigma}\), the functor \(\pr_{\Sigma}^{*}\) is fully faithful. Thus \(\Psi = \Phi \circ \pr_{\Sigma}^{*}\) is fully faithful and \(Q_b = \Psi(k(b))\), where \(k(b)\) is the skyscraper sheaf at \(b\). The essential image of \(\Psi\) is admissible because \(\Db(\Sigma)\) is saturated \cite{BVdB03}. As in the proof of \Cref{lem:fiber-support}, it is stable under tensoring with \(f^{*}L\) for every \(L \in \Pic^{0}(A)\).

Transporting these twists along \(\Psi\) gives a homomorphism from \(\Pic^{0}(A)\) to the group of exact autoequivalences of \(\Db(\Sigma)\) up to isomorphism. Since \(K_{\Sigma}\) is ample, Bondal and Orlov \cite[Theorem~3.1]{BO01} identify this group with \(\Aut(\Sigma) \ltimes (\Pic(\Sigma) \times \mathbb{Z})\). The automorphism group \(\Aut(\Sigma)\) is finite because \(\Sigma\) is of general type. The homomorphism from the divisible group \(\Pic^{0}(A)\) projects trivially to \(\Aut(\Sigma)\) and \(\mathbb{Z}\). The induced autoequivalences are twists by line bundles on \(\Sigma\) and fix \(k(b)\) up to isomorphism. Hence \(Q_b \otimes f^{*}L \simeq Q_b\) for every \(L \in \Pic^{0}(A)\). Since \(\operatorname{End}(Q_b) = \CC\), \Cref{lem:fiber-support} shows that its support lies in a single fiber of \(f\), which is also a fiber of \(h\).
\end{proof}

Write \(\xi = c_{1}(\cO_Y(1))\) and also denote the pullback of \(E\) to \(Y\) by \(E\). The description of the Picard groups of the blow-up and the projective bundle gives
\[
  \Pic(Y) = \mathbb{Z}\,\xi \oplus \mathbb{Z}\,E \oplus h^{*}\Pic(\Sigma).
\]

\begin{lemma}
\label{lem:three-numbers}
Let \(v \in K_{0}(Y)\) be a class of rank zero with \(c_{1}(v) = n \xi + a E + h^{*}D\), where \(n,a \in \mathbb{Z}\) and \(D \in \Pic(\Sigma)\). Then
\begin{equation}
  \label{eq:three-chi}
  \chi_Y(v,v) = \tfrac12 K_Y \cdot c_{1}(v)^{2}
  = mn^{2} + a^{2} + n(K_{\Sigma} \cdot D) - D^{2}.
\end{equation}
The intersections involving \(D\) on the right are computed on \(\Sigma\).
\end{lemma}

\begin{proof}
Since \(v\) has rank zero and \(Y\) is a threefold, \(\operatorname{ch}(v^{\vee})\operatorname{ch}(v) = -c_{1}(v)^{2}\). The codimension-one Todd class is \(-K_Y/2\), so Riemann--Roch gives the first equality in \eqref{eq:three-chi}.

Let \(G = a E + g^{*}D\) on \(\widetilde{\Sigma}\). The projective bundle relation and the relative Euler sequence give
\[
  \xi(\xi - E) = -\pi^{*}c_{2}(\mathcal{V}), \qquad
  K_Y = -2(\xi - E) + h^{*}K_{\Sigma}.
\]
Here, we use \(c_{1}(\mathcal{V}) = -E\) and \(K_{\widetilde{\Sigma}} = g^{*}K_{\Sigma} + E\). Since \(\pi_{*}\xi = 1\) and \(\pi_{*}\xi^{2} = E\), it follows that
\[
  \begin{aligned}
    \pi_{*}\bigl(-(\xi - E)(n\xi + \pi^{*}G)^{2}\bigr)
      &= n^{2}c_{2}(\mathcal{V}) - G^{2}, \\
    \pi_{*}\bigl(\tfrac12 h^{*}K_{\Sigma}(n\xi + \pi^{*}G)^{2}\bigr)
      &= n\,g^{*}K_{\Sigma} \cdot G.
  \end{aligned}
\]
The second equality uses \(E \cdot g^{*}D' = 0\) for every \(D' \in \Pic(\Sigma)\). The second equality in \eqref{eq:three-chi} then follows from \(\deg c_{2}(\mathcal{V}) = m\) and \(E^{2} = -1\).
\end{proof}

\begin{proposition}
\label{prop:three-modular}
Let \(X\) and \(Y\) be as in \Cref{sec:three-construction}. Suppose that \(d \geq 2\) is an integer such that \(D_{1} \cdot D_{2} \in d \mathbb{Z}\) for all \(D_{1}, D_{2} \in \Pic(\Sigma)\). If there is a fully faithful exact functor \(\Db(X) \to \Db(Y)\), then \(-m\) is a square modulo \(d\).
\end{proposition}

\begin{proof}
Suppose there is a fully faithful exact functor \(\Phi : \Db(X) \to \Db(Y)\). Fix \(b \in \Sigma\) and put \(Q = \Phi(\cO_{\ell_{b}})\), where \(\ell_{b} = \{b\} \times \PP^{1}\). By \Cref{lem:three-point-support}, \(Q\) is supported on a fiber \(T = h^{-1}(c)\). The only fiber of codimension one is the irreducible divisor \(Y_o\), of class \(E\). Thus \(\rk Q = 0\) and \(c_{1}(Q) = e E\) for some \(e \in \mathbb{Z}\).

Set \(w_X = [\cO_X(1)] - [\cO_X]\) and \(w = \Phi_{*} w_X\). For any \(t \in \PP^1\), we have \(w_X = [\cO_{\Sigma \times \{t\}}]\). Since both this section and \(\ell_b\) have trivial normal bundles in \(X\), \eqref{eq:euler-self} and full faithfulness give
\[
  \chi_Y(Q,Q) = \chi_Y(w,w) = 0.
\]
By \eqref{eq:three-chi}, \(\chi_Y(Q,Q) = e^{2}\), so \(c_{1}(Q) = 0\). Let \(\gamma = -c_{2}(Q) \in H^{4}(Y,\mathbb{Z})\). For a class \(v \in K_{0}(Y)\), Serre duality gives \(\chi_Y(Q,v) = -\chi_Y(v,Q \otimes \omega_Y)\). The Chern character of \([Q] - [Q \otimes \omega_Y]\) is \(-c_1(\omega_Y) \cup \gamma\). Riemann--Roch therefore gives
\[
  \chi_Y(v,Q) + \chi_Y(Q,v) = -\rk(v) \, K_Y \cdot \gamma.
\]
On \(X\), restriction to \(\ell_b\) and Serre duality give
\[
  \chi_X(\cO_X(i),\cO_{\ell_b}) = 1-i, \qquad
  \chi_X(\cO_{\ell_b},\cO_X(i)) = 1+i
  \qquad (i = 0,1).
\]
The symmetrized Euler pairing of \(Q\) is thus \(2\) for \([\Phi(\cO_X)]\) and \(0\) for \(w\). It follows that \(K_Y \cdot \gamma \ne 0\) and \(\rk w = 0\). Since \(\rk w = 0\) and \(\operatorname{ch}(Q) \in H^{\geq 4}(Y)\), another application of Riemann--Roch gives
\[
  -c_{1}(w) \cdot \gamma = \chi_Y(w,Q) = \chi_X(w_X,\cO_{\ell_b}) = -1.
\]

Write \(c_{1}(w) = n \xi + a E + h^{*}D\) with \(D \in \Pic(\Sigma)\). We have \(h^{*}D \cdot \gamma = 0\) and therefore \(1 = n(\xi \cdot \gamma) + a(E \cdot \gamma)\). Both intersection numbers are integers, so \(\gcd(n,a) = 1\). Applying \eqref{eq:three-chi} to \(w\) gives
\[
  mn^{2} + a^{2} \equiv 0 \pmod d.
\]
A prime dividing both \(n\) and \(d\) would divide \(a\) by this congruence. Thus \(n\) is invertible modulo \(d\), and \(-m \equiv (a n^{-1})^{2} \pmod d\).
\end{proof}

\subsection{The explicit example}
\label{sec:three-proof}

\begin{theorem}
\label{thm:three-general}
Let \(A\) be an abelian threefold, \(H\) a very ample divisor on \(A\), and \(\Sigma \in |3 H|\) a very general member. Fix \(o \in \Sigma\) and \(m \geq 1\) with \(m \equiv 1 \pmod{3}\). Let \(X\) and \(Y\) be as in \Cref{sec:three-construction}, and let \(W\), \(p\), \(q\) and \(F\) be as in \Cref{prop:three-resolution}.
\begin{enumerate}
\item The varieties \(X\) and \(Y\) are smooth projective threefolds with a smooth projective common resolution
\[
  X \xleftarrow{p} W \xrightarrow{q} Y
\]
such that the difference of the canonical divisors is exactly
\[
  q^{*} K_{Y} - p^{*} K_{X} = 2 F,
\]
where \(F\) is a prime divisor. In particular, \(X <_{K} Y\).
\item There is no fully faithful exact functor \(\Db(X) \to \Db(Y)\).
\end{enumerate}
\end{theorem}
\begin{proof}
The surface \(\Sigma\) is smooth, and \(K_{\Sigma} = 3 H|_{\Sigma}\) is ample by adjunction. The common resolution of \Cref{prop:three-resolution}, together with \eqref{eq:three-prime}, gives \textup{(i)}.

For an integer \(d \geq 2\) and a very general member \(\Sigma' \in |dH|\), the restriction map \(\Pic(A) \to \Pic(\Sigma')\) is an isomorphism by the Noether--Lefschetz theorem of Brevik and Nollet \cite[Corollary~2]{BN20}, since \(K_A\) is trivial and \(H^{0}(A,\cO_A(dH)) \ne 0\). For any \(D_1,D_2 \in \Pic(\Sigma')\) with lifts \(\widetilde D_1,\widetilde D_2\) to \(A\), we get
\[
  (D_1 \cdot D_2)_{\Sigma'}
  = d \, (H \cdot \widetilde D_1 \cdot \widetilde D_2)_{A}.
\]
For \(d=3\), \Cref{prop:three-modular} gives \textup{(ii)} because \(-m \equiv 2 \pmod 3\) and \(2\) is not a square modulo \(3\). The case \(m=1\) proves \Cref{thm:three}.
\end{proof}

\begin{remark}
\label{rem:three-variants}
For any integer \(d \geq 2\), a very general member \(\Sigma\) of \(|dH|\) has ample canonical bundle \(K_{\Sigma} = d H|_{\Sigma}\). The calculation above shows that the intersection numbers of any two divisors on \(\Sigma\) are divisible by \(d\). The same construction gives a counterexample whenever \(-m\) is a nonsquare modulo \(d\), by \Cref{prop:three-modular}.
\end{remark}

\begin{remark}
\Cref{thm:main,thm:three} disprove the inequality part of \Cref{conj:dk} in every dimension at least three. However, these examples are not counterexamples to the equivalence part of the DK conjecture, and they do not contradict the existence of fully faithful functors for divisorial contractions or flips whose source and target are smooth.
\end{remark}

\printbibliography


\end{document}